\documentclass[11pt]{amsart}

\usepackage{amsmath, amsfonts, amssymb,amsthm}
\usepackage{amstext}
\usepackage{mathrsfs}
\usepackage{float,epsf,subfigure}
\usepackage[all,cmtip]{xy}
\usepackage{hyperref}
\usepackage{algorithm}
\usepackage{algorithmic}
\usepackage{mathtools}
\usepackage{float}
\usepackage{bm}

\makeatletter
\@namedef{subjclassname@2020}{\textup{2020} Mathematics Subject Classification}
\makeatother

\newtheorem{theorem}{Theorem}[section]

\newtheorem{pro}[theorem]{Proposition}

\newtheorem{def-thm}[theorem]{Definition-Theorem}
\newtheorem{lemma}[theorem]{Lemma}

\newtheorem{theoremalpha}{Theorem}

\theoremstyle{plain}
\theoremstyle{definition}

\def\ord{{\rm{ord}}}

\newcommand{\C}{\mathbb{C}}

\newcommand{\dd}{\mathrm{d}}

\newcommand{\Nb}{\overline{N}}
\newcommand{\Z}{\mathbb{Z}}

\begin{document}
\title[]{A Malmquist--Yosida type theorem for Schwarzian differential equations with small meromorphic coefficients}
\author{J. Zhang, D. H. Zhao and L. W. Liao}

\address{School of Mathematics, China University of Mining and Technology, \mbox{Xuzhou} 221116, P. R. China}
\email{zhangjie1981@cumt.edu.cn}

\address{School of Mathematics, Nanjing University, Nanjing 210093, P. R. China, }
\email{donghaizhao2021@163.com}

\address{School of Mathematics, Nanjing University, Nanjing 210093, P. R. China}
\email{maliao@nju.edu.cn}

\begin{abstract}
Let $f$ be a transcendental meromorphic function in the plane.
Suppose that $(S_f)^m=P(z,f)/Q(z,f)$, where $S_f$ is the
Schwarzian derivative of $f$ and $m$ is a positive integer.
The polynomials $P$ and $Q$ in $f$ have coefficients small
with respect to $f$. We prove that $S_f$ is rational in $f$
over the same field of small functions, with three exceptions.
All three exceptions are autonomous. We give their Schwarzian
equations explicitly.
\end{abstract}

\maketitle

\section{Introduction}

Let $f$ be a nonconstant meromorphic function in $\C$. Its
Schwarzian derivative is
\begin{equation}\label{eq:schwarzian}
 S_f:=\left(\frac{f''}{f'}\right)'
       -\frac12\left(\frac{f''}{f'}\right)^2
     =\frac{f'''}{f'}-\frac32\left(\frac{f''}{f'}\right)^2.
\end{equation}
We consider the equation
\begin{equation}\label{eq:main}
 (S_f)^m=\frac{P(z,f)}{Q(z,f)}.
\end{equation}
Here $m$ is a positive integer. The polynomials $P(z,f)$ and
$Q(z,f)$ in $f$ are relatively prime. Their coefficients are
meromorphic in $\C$. We take $Q$ to be monic. We exclude $P\equiv0$, since
$S_f\equiv0$ implies that $f$ is fractional linear.
We call \eqref{eq:main} autonomous if the coefficients of
$P$ and $Q$ are constants.

A meromorphic function $a$ is small with respect to $f$ if
\begin{equation}\label{eq:small}
 T(r,a)=o(T(r,f))\qquad (r\to\infty,\ r\notin E),\qquad
 \int_{E\cap[1,\infty)}\dd r<\infty.
\end{equation}
The set $E$ may depend on $a$. Let $f$ be a transcendental
meromorphic solution of \eqref{eq:main}. We call $f$
\emph{admissible} if the coefficients of $P$ and $Q$ are
small with respect to $f$.

Ishizaki \cite[Theorem~2]{Ishizaki1991} studied the possible
denominators in \eqref{eq:main}. For $m=1$ he obtained a
classification of admissible solutions
\cite[Theorem~1.1]{Ishizaki1997}. Liu \cite[Theorems~1.1 and~1.2]{Liu2025}
treated arbitrary powers for rational coefficients. He also
studied the case $m=1$ for small meromorphic coefficients.
In \cite[Theorem~2]{FirstPower} we gave a further classification
for $m=1$.

When does \eqref{eq:main} reduce to the first power?
We may use a constant M\"obius transformation
\begin{equation}\label{eq:mobius}
 L(z)=\frac{az+b}{cz+d},\qquad a,b,c,d\in\C,\quad ad-bc\ne0.
\end{equation}
Indeed, if $u=L(f)$, then
\begin{equation}\label{eq:invariance}
 S_f=S_u,\qquad T(r,f)=T(r,u)+O(1).
\end{equation}
We write $R(z,f)$ for a rational function of $f$ with
coefficients small with respect to $f$.
For the autonomous equations we use the notation of
Laine \cite[Theorem~10.4]{Laine1993}. See also
\cite[Theorems~4--6]{LiaoWu} and \cite{Conte}.

\begingroup
\setlength{\jot}{5pt}
\setlength{\abovedisplayskip}{6pt}
\setlength{\belowdisplayskip}{6pt}
\setlength{\parskip}{3pt}
\begin{theoremalpha}\label{thm:main}
Let $f$ be an admissible solution of \eqref{eq:main}.
Then exactly one of the following alternatives holds.

\noindent\textup{(i)} The function $f$ satisfies
\begin{equation}\label{eq:descent}
 S_f=R(z,f).
\end{equation}
The classification in \cite[Theorem~2]{FirstPower} applies to $f$.

\noindent\textup{(ii)} The equation is autonomous. For some $L$ as in
\eqref{eq:mobius}, $u=L(f)$ satisfies one of the following
Schwarzian equations.
\begin{align}
 (S_u)^3&=c\,\frac{(u-\sigma_1)^3(u-\sigma_2)^3}
                    {(u-\tau_1)^2(u-\tau_2)^2(u-\tau_3)^2},
   \label{eq:cubic-schwarzian}\\
 (S_u)^2&=c\,\frac{(u-\sigma_1)^2(u-\sigma_2)^2}
                    {(u-\tau_1)^2(u-\tau_2)(u-\tau_3)},
   \label{eq:quartic-schwarzian}\\
 (S_u)^3&=c\,\frac{(u-\sigma_1)^3(u-\sigma_2)^3}
                    {(u-\tau_1)^3(u-\tau_2)^2(u-\tau_3)}.
   \label{eq:sextic-schwarzian}
\end{align}
In each equation $c$ is a nonzero constant and
$\sigma_1,\sigma_2,\tau_1,\tau_2,\tau_3$ are distinct constants.
The poles and their orders determine $\{\sigma_1,\sigma_2\}$.
\end{theoremalpha}
\endgroup

With the poles normalized as in Section~\ref{sec:general},
Theorems~5, 6 and 4 of Liao and Wu \cite{LiaoWu} apply to
\eqref{eq:cubic-schwarzian}, \eqref{eq:quartic-schwarzian}
and \eqref{eq:sextic-schwarzian}, respectively.
Thus in case \textup{(ii)} $u$ is an elliptic function.
Since $f=L^{-1}(u)$, the functions $f$ and $u$ have the same
periods. Hence $f$ is elliptic as well.

The reduction and the three exceptions also hold if one
allows a set of finite logarithmic measure in \eqref{eq:small}.
In that case one uses $\int_{E\cap[1,\infty)}\dd r/r<\infty$
throughout, also for the coefficients of $R$.
The direct appeal to \cite[Theorem~2]{FirstPower} uses
\eqref{eq:small} as stated.

\noindent\textbf{Notation.}
We follow Laine \cite[Chapter~2]{Laine1993}. Let $m(r,f)$
be the proximity function and $N(r,f)$ the counting function
of the poles of $f$. Then \mbox{$T(r,f)=m(r,f)+N(r,f)$}.
For $a\in\C$, the functions
\[
 N\left(r,\frac{1}{f-a}\right)
 \quad\text{and}\quad
 \Nb\left(r,\frac{1}{f-a}\right)
\]
count the $a$-points of $f$ with and without multiplicities,
respectively. Similarly, $\Nb(r,f)$ counts each pole only once.

We denote by $S(r,f)$ any quantity which is $o(T(r,f))$ as
$r\to\infty$ outside a set of finite linear measure. The
exceptional set may vary from one occurrence to the next.
Following \cite[Proposition~2.2.4]{Laine1993}, we write
\[
 S(f):=\{a\mid a\text{ is meromorphic in }\C
                         \text{ and }T(r,a)=S(r,f)\}
\]
for the field of small functions of $f$. By \eqref{eq:invariance},
$S(u)=S(f)$ whenever $u=L(f)$ with $L$ as
in \eqref{eq:mobius}. Thus we may write $S(r,u)$ in place of
$S(r,f)$.
\section{Lemmas}\label{sec:lemmas}

The first lemma combines the Valiron--Mohon'ko theorem
and the lemma on the logarithmic derivative.

\begin{lemma}[{\cite[Theorems~2.2.5 and~2.3.3, Corollary~2.3.4]{Laine1993}}]
\label{lem:field}
Let $f$ be transcendental and meromorphic in $\C$. Let $F(z,f)$
be rational in $f$ over $S(f)$. If $d$ is the larger of the
degrees of the numerator and denominator in lowest terms, then
\begin{equation}\label{eq:valiron}
 T(r,F(z,f))=dT(r,f)+S(r,f).
\end{equation}
Moreover,
\[
 m\left(r,\frac{f^{(k)}}f\right)=S(r,f)\qquad (k=1,2,\ldots).
\]
\end{lemma}

In particular, $f$ is transcendental over $S(f)$ and $S(f)$
is closed under differentiation. We shall also use the
standard consequences
\[
 T(r,f')\le 2T(r,f)+S(r,f),\qquad m(r,S_f)=S(r,f).
\]

\begin{lemma}[Ishizaki, {\cite[Lemma~2.4]{Ishizaki1997}}]\label{lem:den}
Let $f$ be transcendental and meromorphic in $\C$.

\noindent\textup{(i)} Let $P$ and $Q$ be relatively prime
polynomials in $f$ over $S(f)$. Then
\begin{equation}\label{eq:full}
 m\left(r,\frac{P(z,f)}{Q(z,f)}\right)=S(r,f)
 \quad\Longrightarrow\quad
 m\left(r,\frac1{Q(z,f)}\right)=S(r,f).
\end{equation}

\noindent\textup{(ii)} Let $D=D(z,f)$ be a polynomial of degree $d$
in $f$ over $S(f)$. If $m(r,1/D)=S(r,f)$, then for every
differential polynomial $\Omega$ in $f$ of total degree at
most $d$ with coefficients in $S(f)$ we have
\begin{equation}\label{eq:ish}
 m\left(r,\frac{\Omega}{D(z,f)}\right)=S(r,f).
\end{equation}
\end{lemma}

In Yamanoi's theorem we take the intermediate map to be the
identity. All counts and characteristics are divided by the
degree of the covering. Here $N_{\rm ram}(r)$ counts ramification
with multiplicity, and $\Nb(r,a,f)$ counts each point where
$f=a$ once.

\begin{lemma}[Yamanoi, {\cite[Theorem~1, \textup{(1.1.2)}]{Yamanoi2004}}]
\label{lem:cover}
Let $f$ be a nonconstant meromorphic function on a finite
branched covering of $\C$. Let $a_1,\ldots,a_q$ be distinct
meromorphic functions on the same surface, with
$f\not\equiv a_j$ for each $j$. For every $\epsilon>0$ there
is a constant $C_\epsilon>0$ such that
\begin{equation}\label{eq:smt}
 \begin{aligned}
 (q-2-\epsilon)T(r,f)
 &\le \sum_{j=1}^q\Nb(r,a_j,f)+N_{\rm ram}(r)\\
 &\quad+C_\epsilon\left(\sum_{j=1}^q T(r,a_j)+N_{\rm ram}(r)\right)
 \end{aligned}
\end{equation}
outside a set $E$ with $\int_{E\cap[e,\infty)}\dd r/(r\log r)<\infty$.
\end{lemma}

\begin{lemma}[Ishizaki, {\cite[Lemma~2 and Theorem~2]{Ishizaki1991}}]
\label{lem:poles}
Let $f$ be an admissible solution of \eqref{eq:main} with
$\deg_f P=\deg_f Q$. Suppose that $Q$ has $t$ distinct
nonconstant roots and $s$ distinct constant roots
$\tau_1,\ldots,\tau_s$ over an algebraic closure of $S(f)$.
Each nonconstant root has multiplicity $2m$. The multiplicity
of $\tau_j$ is $2m/n_j$ for some integer $n_j\ge2$. Moreover,
\[
 t+\sum_{j=1}^s\left(1-\frac1{n_j}\right)\le2.
\]
\end{lemma}

We compare Laurent coefficients as in Laine
\cite[Lemmas~10.7--10.9]{Laine1993}. We use Ishizaki's lemma
\cite[Lemma~A]{Ishizaki1991} in the following form.

\begingroup
\setlength{\parskip}{3pt}
\begin{lemma}[{\cite[Lemma~5, p.~2097]{ZhangLiaoWuZhao2024}}]\label{lem:local}
Let $f$ be meromorphic, $f'\not\equiv0$.

\noindent\textup{(a)} At a simple pole of $f$, $S_f$ is analytic.

\noindent\textup{(b)} If $z_0$ is a multiple pole of $f$ or a
zero of $f'$, then $S_f$ has a double pole at $z_0$.
If $n\ge2$, $c_n\ne0$ and
\[
 \begin{aligned}
 f(z)&=c_n(z-z_0)^{-n}+c_{n-1}(z-z_0)^{1-n}+\cdots
                \quad\text{or}\\
 f(z)&=c_0+c_n(z-z_0)^n+c_{n+1}(z-z_0)^{n+1}+\cdots,
 \end{aligned}
\]
then the two expansions of $S_f$ are, respectively,
\begin{equation}\label{eq:principal}
 \begin{aligned}
 S_f&=\frac{1-n^2}{2(z-z_0)^2}
      +\frac{(n^2-1)c_{n-1}}{n c_n(z-z_0)}+O(1),\\
 S_f&=\frac{1-n^2}{2(z-z_0)^2}
      +\frac{(1-n^2)c_{n+1}}{n c_n(z-z_0)}+O(1).
 \end{aligned}
\end{equation}

\noindent\textup{(c)} For every constant M\"obius transformation $L$,
$S_{L\circ f}=S_f$.
\end{lemma}
\endgroup

\begin{lemma}[{\cite[Lemma~2.6, p.~5]{FirstPower}}]\label{lem:riccati}
Let $m$ be a positive integer. Suppose that $u$ is transcendental
and meromorphic in $\C$ and satisfies
\[
 (S_u)^m=\frac{P(z,u)}{(u+b)^{2m}},\qquad P(z,-b)\not\equiv0,
\]
where $b\in S(u)$ and $P(z,u)$ is a polynomial in $u$ over
$S(u)$. Then $b$ is nonconstant, $\deg_u P\le2m$, and
\[
 u'=\alpha(z)(u+b)^2+\beta(z)(u+b),\qquad
 \alpha,\beta\in S(u).
\]
The case $\alpha\equiv0$ is included.
\end{lemma}

In the following sections we omit the zeros and poles of
the finitely many nonzero small functions involved in each
calculation. These include the leading coefficients, the
discriminants of irreducible factors and the resultants of
relatively prime factors. We call the remaining points
\emph{ordinary}. The omitted points have reduced counting
function $S(r,f)$.

The proofs of Lemmas~\ref{lem:poles} and \ref{lem:riccati}
also apply with finite logarithmic measure, since the estimates
in Lemmas~\ref{lem:field} and \ref{lem:den} remain valid.

\section{Two fixed poles}\label{sec:two}

\begin{pro}\label{prop:two}
Let $f$ be an admissible solution of \eqref{eq:main}.
Suppose that the rational function of $f$ in \eqref{eq:main}
has exactly two distinct poles on the Riemann sphere.
If both poles are constant, then $f$ satisfies \eqref{eq:descent}.
\end{pro}

\begin{proof}
Choose a constant M\"obius transformation which sends the two
poles of $P/Q$ to $0$ and $\infty$. Write $u$ for the new
dependent variable. By \eqref{eq:invariance} it suffices to
prove that $S_u$ is rational in $u$ over $S(u)$.

The right side is a Laurent polynomial in $u$. Let $p$ and
$-q$ be its highest and lowest exponents, where $p,q>0$.
The denominators in $u$ and $1/u$ are $u^q$ and $(1/u)^p$,
respectively. Thus \eqref{eq:full} gives
$m(r,u)+m(r,1/u)=S(r,u)$.

Let $N_0$ count only ordinary points, with multiplicities.
Every pole of $(S_u)^m$ has order $2m$. Hence the omitted
poles contribute only $S(r,u)$. By Lemma~\ref{lem:field},
\[
 \begin{aligned}
 pN_0(r,u)+qN_0\left(r,\frac1u\right)
 &=N(r,(S_u)^m)+S(r,u)\\
 &=(p+q)T(r,u)+S(r,u).
 \end{aligned}
\]
Since each count on the left is at most $T(r,u)+O(1)$,
both are equal to $T(r,u)+S(r,u)$.
Comparison of the pole orders in \eqref{eq:main}
shows that all ordinary poles of $u$ have the same order $A\ge2$.
Likewise all ordinary zeros have the same order $B\ge2$.
Hence
\begin{equation}\label{eq:laurent}
 (S_u)^m=\sum_{j=-2m/B}^{2m/A}p_j u^j,\qquad
 p_j\in S(u),\qquad p_{2m/A}p_{-2m/B}\ne0.
\end{equation}
There are no other ordinary critical points.

To prove $A=B$, we compare the first two Laurent coefficients.
At an ordinary zero or pole $z_0$ of $u$, write $s=B$ or
$s=-A$, respectively. Let
\[
 u(z)=\beta(z-z_0)^s+\alpha(z-z_0)^{s+1}
                  +O((z-z_0)^{s+2}),\qquad \beta\ne0,
\]
be the Laurent expansion of $u$ at $z_0$. Then
\begin{equation}\label{eq:local}
 \begin{aligned}
 \frac{u'}u&=\frac{s}{z-z_0}+\frac{\alpha}{\beta}+O(z-z_0),\\
 \frac{u''}{u'}&=\frac{s-1}{z-z_0}
        +\frac{(s+1)\alpha}{s\beta}+O(z-z_0).
 \end{aligned}
\end{equation}
For $s=-A$ we use the first expansion in \eqref{eq:principal}.
For $s=B$ we use the second. In either case,
\[
 S_u=\frac{1-s^2}{2(z-z_0)^2}
       +\frac{(1-s^2)\alpha}{s\beta(z-z_0)}+O(1).
\]
Since $|s|\ge2$, only $p_{-2m/s}u^{-2m/s}$ on the right of
\eqref{eq:laurent} contributes to the first two coefficients.
Comparing the coefficients of $(z-z_0)^{-2m}$, we get
\[
 p_{-2m/s}(z_0)\beta^{-2m/s}=\left(\frac{1-s^2}{2}\right)^m.
\]
Compare the coefficients of $(z-z_0)^{1-2m}$ and divide by
the common leading coefficient. We obtain
\[
 \frac{2m\alpha}{s\beta}
 =\frac{p_{-2m/s}'(z_0)}{p_{-2m/s}(z_0)}-\frac{2m\alpha}{s\beta}.
\]
Hence
\begin{equation}\label{eq:jet}
 \frac{2\alpha}{s\beta}=L_s(z_0),\qquad
 L_s:=\frac{p_{-2m/s}'}{2mp_{-2m/s}}.
\end{equation}
Consider the two functions
\[
 W_s:=\frac{u''}{u'}-\left(1-\frac1s\right)\frac{u'}u-L_s,
                    \qquad s=B,-A.
\]
By \eqref{eq:local} and \eqref{eq:jet}, $W_B$ vanishes at
every ordinary zero of $u$. It has a simple pole at each
ordinary pole of $u$, with residue $-A/B-1$.
For $W_{-A}$ the roles of zeros and poles are interchanged.

The logarithmic derivatives have at most simple poles and
small proximity functions. Hence
\[
 T(r,W_B)=\frac{T(r,u)}{A}+S(r,u),\qquad
 T(r,W_{-A})=\frac{T(r,u)}{B}+S(r,u).
\]
Their product $H:=W_BW_{-A}$ has no ordinary poles.
Thus $T(r,H)=S(r,u)$. Each factor has poles, so neither
vanishes identically. It follows from $W_B=H/W_{-A}$ that
the two characteristics differ by $S(r,u)$. Hence $A=B$.

Denote their common value by $n$. We claim that
\begin{equation}\label{eq:monomial}
 u=dW_n^n,\qquad d\in S(u),\quad d\not\equiv0.
\end{equation}
Omit also the zeros and poles of $H$. Since $1/W_n=W_{-n}/H$,
the ordinary zeros of $W_n$ are simple and coincide with those
of $u$. The same is true of the poles of $W_n$.
Thus $u/W_n^n$ has no ordinary poles. Since $1/W_n=W_{-n}/H$,
the preceding count for the poles of $u$ and the fact that
$W_{-n}$ has only simple poles give $N(r,u/W_n^n)=S(r,u)$.
The same identity gives
$m(r,1/W_n)=S(r,u)$. This proves
\eqref{eq:monomial}.

Take a local branch of $w^n=u$. The chain rule gives
\begin{equation}\label{eq:localJ}
 J:=S_w=S_u+\frac{n^2-1}{2n^2}\left(\frac{u'}u\right)^2.
\end{equation}
The right side is single-valued. At every ordinary zero or
pole of $u$ the function $w$ has a simple zero or pole.
At all other ordinary points it is locally univalent.
Thus $J$ has no ordinary poles. Its other poles have order
at most two. Its proximity function is small by
Lemma~\ref{lem:field}, so $J\in S(u)$.

Subtract the two expressions for $W_n$ and $W_{-n}$. We get
\begin{equation}\label{eq:twoS}
 \begin{aligned}
 \frac{u'}u&=\frac n2\left(W_n-\frac{H}{W_n}+L_n-L_{-n}\right),\\
 S_u&=J-\frac{n^2-1}{8}\left(W_n-\frac{H}{W_n}+L_n-L_{-n}\right)^2.
 \end{aligned}
\end{equation}
By \eqref{eq:monomial} and Lemma~\ref{lem:field}, $W_n$ is
transcendental over $S(u)$. Let $\zeta$ be a primitive
$n$th root of unity. Replacing $W_n$ by $\zeta W_n$ fixes $u$,
and hence fixes $(S_u)^m$ by \eqref{eq:laurent}. It therefore
multiplies $S_u$ by an $m$th root of unity $\xi$.
The coefficients of $W_n^2$ and $W_n^{-2}$ in \eqref{eq:twoS}
are nonzero. They give $\zeta^2=\xi=\zeta^{-2}$. Thus $n$
is either two or four. If $n=2$, the expression for $S_u$
is even in $W_n$. Since $W_n^2=u/d$, it is rational in $u$
over $S(u)$, as required.

It remains to rule out $n=4$. In this case $\xi=-1$.
Comparing coefficients in \eqref{eq:twoS}, we get
$L_4=L_{-4}$. The constant term in $S_u$ also vanishes.
Recall that $w^4=u$. From
\eqref{eq:twoS} we obtain
\begin{equation}\label{eq:wric}
 w'=a(w^2+\rho),\qquad
 a=\frac{W_4}{2w},\qquad \rho=-H\left(\frac{w}{W_4}\right)^2.
\end{equation}
Since $(w/W_4)^4=d$ by \eqref{eq:monomial}, both $a$ and $\rho$
are nonzero and algebraic over $S(u)$. We show that
$\rho$ is constant.

Differentiating $w'=a(w^2+\rho)$ gives
\[
 \frac{w''}{w'}=2aw+\frac{a'}a+\frac{\rho'}{w^2+\rho}.
\]
Since $w^4=u$, the function $w$ is transcendental over the
algebraic closure of $S(u)$. We may therefore compare
coefficients in $S_w=J$ as an identity of rational functions
of $w$. Let $r^2=-\rho$. At $w=r$ the principal part of
$w''/w'$ is $-r'/(w-r)$. Since $w'=a(w-r)(w+r)$, the
coefficient of $(w-r)^{-2}$ in $(w''/w')'$ is $-(r')^2$.
The corresponding coefficient in $S_w$ is $-3(r')^2/2$.
But $J$ is independent of $w$. Thus $r'=0$ and
$\rho=-r^2$ is a nonzero constant.

It now follows from \eqref{eq:wric} and $u=w^4$ that
\[
 \begin{aligned}
 S_w&=\left(\frac{a'}a\right)'-\frac12\left(\frac{a'}a\right)^2
         +2\rho a^2,\\
 S_u&=S_w-\frac{15}2a^2(w+\rho/w)^2.
 \end{aligned}
\]
Since $w/W_4$ is algebraic over $S(u)$, the constant
term in powers of $w$ also vanishes. Hence
\[
 \left(\frac{a'}a\right)'-\frac12\left(\frac{a'}a\right)^2=13\rho a^2.
\]
Choose $\lambda^2=26\rho$ and put
$M_\pm=a'/a\pm\lambda a$. Then
\[
 M_\pm'-M_\pm^2/2=(13\rho-\lambda^2/2)a^2=0.
\]
Each nonzero $M_\pm$ satisfies $(1/M_\pm)'=-1/2$, so it is
of the form $-2/(z-z_\pm)$. Since $M_+\ne M_-$, the function
$a=(M_+-M_-)/(2\lambda)$ extends to a rational function.
It has a simple pole at some finite point $z_*$ with residue
$\pm1/\lambda$.

Since $r^2=-\rho$, \eqref{eq:wric} gives
\[
 \frac{\dd}{\dd z}\log\frac{w-r}{w+r}=2ra.
\]
On the covering $z-z_*=t^4$, the quotient is meromorphic in
$t$ because $w^4=u$. Thus the residue of $2ra$ at $z_*$
belongs to $\tfrac14\Z$. But its square is
$4r^2/\lambda^2=-2/13$, a contradiction.
\end{proof}

\section{One fixed pole}\label{sec:one}

\begin{pro}\label{prop:one}
Let $f$ be an admissible solution of \eqref{eq:main}.
Suppose that the rational function of $f$ in \eqref{eq:main}
has exactly one pole on the Riemann sphere.
If this pole is constant, then $f$ satisfies \eqref{eq:descent}.
\end{pro}

\begin{proof}
Send the pole of $P/Q$ to $\infty$ by a constant M\"obius
transformation. For the new function $u$ the equation reads
\begin{equation}\label{eq:poly}
 (S_u)^m=P(z,u)=bu^d+b_{d-1}u^{d-1}+\cdots+b_0,
\end{equation}
where $d\ge1$, $b,b_j\in S(u)$ and $b\not\equiv0$.
Applying \eqref{eq:full} to $1/u$ gives $m(r,u)=S(r,u)$.
Counting ordinary poles as in Section~\ref{sec:two}, we get
\[
 dN_0(r,u)=N(r,(S_u)^m)+S(r,u)=dT(r,u)+S(r,u).
\]
Each ordinary pole has order $n\ge2$, where $nd=2m$.
There are no ordinary zeros of $u'$. Hence
\[
 \Nb(r,u)=\frac1n T(r,u)+S(r,u),\qquad
 \Nb\left(r,\frac1{u'}\right)=S(r,u).
\]

We first use the expansion of $u''/u'$ at the poles of $u$
to obtain a Riccati equation. Put
\[
 L:=\frac{b'}{2mb},\qquad q:=\frac{u''}{u'},\qquad
 y:=\frac{L-q}{n+1}.
\]
At an ordinary pole $z_0$ we have the Laurent expansion
\[
 u(z)=\beta(z-z_0)^{-n}+\alpha(z-z_0)^{1-n}
                   +O((z-z_0)^{2-n}),\qquad\beta\ne0.
\]
Using the first expansion in \eqref{eq:principal} and comparing
coefficients as in \eqref{eq:local}--\eqref{eq:jet} with $s=-n$,
we obtain
\[
 \frac{\alpha}{\beta}=-\frac n2L(z_0),\qquad
 y(z)=(z-z_0)^{-1}+\frac12L(z_0)+O(z-z_0).
\]
It follows that $H:=y'+y^2-Ly$ is regular there.
Since $q$ and $L$ have only simple poles, $N(r,H)=S(r,u)$.
The lemma on the logarithmic derivative gives
$m(r,y)+m(r,y')=S(r,u)$. Hence
\[
 H\in S(u),\qquad T(r,y)=\frac1n T(r,u)+S(r,u).
\]
In particular, $y$ is transcendental. Substituting
$q=L-(n+1)y$ in $S_u=q'-q^2/2$, we obtain
\begin{equation}\label{eq:y}
 \begin{aligned}
 y'&=-y^2+Ly+H,\\
 S_u&=-c_n(y^2+h),\qquad c_n=(n^2-1)/2,\\
 c_nh&=(n+1)H-L'+L^2/2.
 \end{aligned}
\end{equation}

The ordinary poles of $u$ have reduced counting function
$T(r,u)/n+S(r,u)$. Thus a small function which vanishes
at all these poles must vanish identically.

Let $\gamma=-b_{d-1}/(db)$. The two highest powers of $u$
in $b(u-\gamma)^d$ agree with those in $P(z,u)$.
Thus at an ordinary pole $z_0$ we have
\[
 (-c_n)^m(y^2+h)^m=P(z,u)
       =b(u-\gamma)^d\bigl(1+O((z-z_0)^{2n})\bigr).
\]
For $d=1$ the last factor is one. Since $nd=2m$, we get
\begin{equation}\label{eq:expansion}
 u=\gamma+\lambda(y^2+h)^{n/2}+O((z-z_0)^n),\qquad
 \lambda^d=\frac{(-c_n)^m}{b}.
\end{equation}
Here $(y^2+h)^{n/2}$ means $y^n(1+h/y^2)^{n/2}$ with the
last factor equal to one at $z_0$. Choose the local holomorphic
root $\lambda$ to match the leading coefficient of $u$.
We have $\lambda'/\lambda=-nL$. We do not assume that $\lambda$
is single-valued in the plane.

We shall use \eqref{eq:expansion} to compare the coefficients
in $u''=qu'$. By \eqref{eq:y},
\[
 (y^2+h)'=2L(y^2+h)-2y^3+2Hy+h'-2Lh.
\]
Differentiate \eqref{eq:expansion} and use $\lambda'=-nL\lambda$.
The terms containing $L(y^2+h)^{n/2}$ cancel. We obtain
\begin{equation}\label{eq:test}
 \begin{aligned}
 u'={}&\gamma'+n\lambda(y^2+h)^{n/2-1}
       \left(-y^3+Hy+\frac{h'}{2}-Lh\right)\\
      &+O((z-z_0)^{n-1}).
 \end{aligned}
\end{equation}
Differentiate \eqref{eq:test} once more and subtract $qu'$.
Use $q=L-(n+1)y$ and $y'=-y^2+Ly+H$.

After factoring out $n\lambda(y^2+h)^{n/2-2}$, we see that
the terms in $y^6$ and $y^5$ cancel. Since $u''-qu'=0$, we get
\begin{equation}\label{eq:coeff}
 \begin{aligned}
 0={}&\gamma''-q\gamma'+n\lambda(y^2+h)^{n/2-2}\\
 &\quad\times\Big\{-\bigl((n-1)H+(n-2)h\bigr)y^4\\
 &\qquad+\left[H'-2LH+\tfrac{5-n}{2}(h'-2Lh)\right]y^3\\
 &\qquad+\bigl[(n-1)H^2+(n-3)Hh\\
 &\qquad\quad+\tfrac12(h'-2Lh)'-\tfrac32 L(h'-2Lh)\bigr]y^2
       +O((z-z_0)^{-1})\Big\}\\
 &\quad+O((z-z_0)^{n-2}).
 \end{aligned}
\end{equation}
The last error term comes from \eqref{eq:test}.
Differentiating a Laurent series lowers its order by at most one.
Since $y=1/(z-z_0)+O(1)$, the first term of $(y^2+h)^{n/2-2}$
is $(z-z_0)^{4-n}$. Also $\gamma''-q\gamma'=O((z-z_0)^{-1})$.
The coefficient of $(z-z_0)^{-n}$ in \eqref{eq:coeff} is therefore
\[
 -n\lambda(z_0)\bigl((n-1)H+(n-2)h\bigr)(z_0).
\]
It vanishes at every ordinary pole. Since $\lambda(z_0)\ne0$,
the small function in parentheses vanishes identically. Thus
\begin{equation}\label{eq:leading}
 (n-1)H+(n-2)h=0.
\end{equation}

Suppose first that $n=2$. Then \eqref{eq:leading} gives $H=0$,
and \eqref{eq:y} yields
\[
 (\lambda y^2)'=-2\lambda y^3,\qquad
 (\lambda y^2)''=q(\lambda y^2)'.
\]
In \eqref{eq:expansion} we have
$u-\lambda y^2=\gamma+\lambda h+O((z-z_0)^2)$.
In particular, the difference on the left is regular at $z_0$.
Since $u''=qu'$, we have
\[
 \left(\frac{(u-\lambda y^2)'}{u'}\right)'=0.
\]
The quotient in parentheses vanishes at $z_0$, since $u'$
has a pole there. Thus $u-\lambda y^2=C$ locally for some
constant $C$.

Now $(u-C)/y^2$ is meromorphic in $\C$. It agrees with
$\lambda$ near $z_0$, so its $d$th power is $(-c_n)^m/b$
throughout $\C$. Thus $\lambda$ extends to a small meromorphic
function. By \eqref{eq:y},
\[
 S_u=-c_n\left(\frac{u-C}{\lambda}+h\right).
\]
Thus $S_u$ is rational in $u$ over $S(u)$.
This proves \eqref{eq:descent} when $n=2$.

Suppose now that $n\ge3$. We shall derive a contradiction.
By \eqref{eq:leading}, the term in $y^4$ in \eqref{eq:coeff}
vanishes. Comparing the coefficients of $(z-z_0)^{1-n}$,
we obtain
\[
 0=H'-2LH+\frac{5-n}{2}(h'-2Lh)
   =\frac{n^2-4n+1}{2(n-2)}(H'-2LH).
\]
Since $n$ is an integer, $H'=2LH$. By \eqref{eq:leading},
$h'=2Lh$ as well.
The term in $y^2$ in \eqref{eq:coeff} now reduces to
$\frac{n-1}{n-2}H^2y^2$. If $n\ge4$, the coefficient of
$(z-z_0)^{2-n}$ in \eqref{eq:coeff} gives $H=0$ in the same way.

If $n=3$, the coefficient of $(z-z_0)^{-1}$ needs more care.
Here $q=-4/(z-z_0)+O(1)$, so $-q\gamma'$ has residue
$4\gamma'(z_0)$. The term in $y^2$ in \eqref{eq:coeff} gives
$6\lambda H^2 y^2/(y^2+h)^{1/2}$, with residue
$6\lambda(z_0)H(z_0)^2$. Thus
\begin{equation}\label{eq:residue}
 4\gamma'(z_0)+6\lambda(z_0)H(z_0)^2=0.
\end{equation}
Suppose $H\not\equiv0$. The small function
\[
 a=-\frac{2\gamma'}{3H^2}
\]
satisfies $a(z_0)=\lambda(z_0)$ at every ordinary
pole. Hence $a^d=(-c_n)^m/b$ identically. Thus $a=\lambda$
near each of these poles. Expanding $(1+h/y^2)^{3/2}$ in
\eqref{eq:expansion} gives
\[
 u-\gamma-a\left(y^3+\frac32hy\right)
       =\frac{3ah^2}{8y}+O((z-z_0)^3).
\]
The left side has small proximity since both $u$ and $y$ do.
It has no ordinary poles. The other poles contribute $S(r,u)$
by the count at the start of the proof and the definition of $y$.
Thus the left side is small.
It vanishes at every ordinary pole of $u$, so it is identically
zero. But the coefficient of $z-z_0$ on the right is
$3a(z_0)h(z_0)^2/8\ne0$. This contradiction gives $H=0$ also
when $n=3$.

In all cases with $n\ge3$ we now have $H=h=0$.
By \eqref{eq:y}, $L'=L^2/2$. Take a local solution of
$v'/v=y$. Then $v''/v'=y+y'/y=L$ and $S_v=0$.
Thus $v$ is fractional linear. It follows that $y=v'/v$
is rational, contrary to $T(r,y)=T(r,u)/n+S(r,u)$.
\end{proof}

\section{Proof of Theorem~\ref{thm:main}}\label{sec:general}

\begin{proof}
Suppose that \eqref{eq:descent} fails. For any $u=L(f)$ as in
\eqref{eq:mobius}, let $S(f)(u)$ denote the field of rational
functions of $u$ over $S(f)$. Then
\begin{equation}\label{eq:notin}
 S_u\notin S(f)(u),\qquad u'\notin S(f)(u).
\end{equation}
The first assertion follows from $S_u=S_f$ and $f=L^{-1}(u)$.
If $u'$ belonged to this field, so would $u''$ and $u'''$
by Lemma~\ref{lem:field}, and hence $S_u$ by \eqref{eq:schwarzian}.

Choose $L$ so that $P/Q$, as a rational function of $f$,
is finite and nonzero at both $L^{-1}(0)$ and $L^{-1}(\infty)$.
Write
\begin{equation}\label{eq:normal}
 (S_u)^m=\frac{P(z,L^{-1}(u))}{Q(z,L^{-1}(u))}
       =\frac{\widehat P(z,u)}{\widehat Q(z,u)}
\end{equation}
in lowest terms with $\widehat Q$ monic. The two polynomials
have the same degree in $u$.

Call a root of $\widehat Q$ fixed if it is constant and moving
otherwise. Let $\tau_1,\ldots,\tau_s$ be the distinct fixed roots.
Let $M(z,u)$ be the product of the distinct monic irreducible
factors of $\widehat Q$ over $S(u)$ with moving roots.
Put $M=1$ if there are none. By Lemma~\ref{lem:poles},
\[
 \widehat Q(z,u)=M(z,u)^{2m}\prod_{j=1}^s(u-\tau_j)^{2m/n_j},
\]
where $n_j\ge2$. With $t=\deg_u M$ we have
\begin{equation}\label{eq:budget}
 t+\sum_{j=1}^s\left(1-\frac1{n_j}\right)\le2.
\end{equation}
At an ordinary zero of $\widehat Q(z,u)$ the left side of
\eqref{eq:normal} has a pole of order $2m$. Hence each ordinary
zero of $M(z,u)$ is simple and each ordinary $\tau_j$-point
of $u$ has multiplicity $n_j$. All these points are zeros
of $u'$. The ordinary poles of $u$ are simple, since the
right side of \eqref{eq:normal} is regular at infinity.

Suppose first that \eqref{eq:budget} is strict. If $s=t=0$,
then $(S_u)^m\in S(u)$, so $S_u\in S(u)$, contrary to
\eqref{eq:notin}. For $t=0$ and $s\in\{1,2\}$, we obtain the same
contradiction from Propositions~\ref{prop:one} and \ref{prop:two}.

If $t\ge1$, then $t=1$ and $s\le1$. Send the fixed root,
if any, to $\infty$ by a constant M\"obius transformation.
We still denote the new function by $u$. The only finite
pole is $-b$ with $b\in S(u)$. Thus
\begin{equation}\label{eq:moving}
 (S_u)^m=\frac{P(z,u)}{(u+b)^{2m}},\qquad P(z,-b)\not\equiv0,
\end{equation}
where $P$ is a polynomial in $u$ over $S(u)$. By Lemma~\ref{lem:riccati},
$u$ satisfies a Riccati equation over $S(u)$. This contradicts
\eqref{eq:notin}.

The remaining case of strict inequality is $t=0$, $s=3$.
Let $\sigma_1,\ldots,\sigma_\ell$ be the distinct roots of
$\widehat P$ with multiplicities $\nu_1,\ldots,\nu_\ell$.
Take the finite covering given by a primitive element of the
splitting field of $\widehat P$ over $S(u)$. The roots are
single-valued there. The root bound for a monic polynomial
gives $T(r,\sigma_i)=S(r,u)$. The covering can branch only
over poles of the coefficients or zeros of the discriminant
of the minimal polynomial of the primitive element.
Thus $N_{\rm ram}(r)=S(r,u)$.

At an ordinary zero of $u-\sigma_i$ of order $j$,
\eqref{eq:normal} gives $m\mid j\nu_i$. Hence
$d_i=m/\gcd(m,\nu_i)$ divides $j$. By the first main theorem,
\[
 \Nb(r,\sigma_i,u)\le\frac{T(r,u)}{d_i}+S(r,u),\qquad
 \Nb(r,\tau_j,u)\le\frac{T(r,u)}{n_j}+S(r,u).
\]
Apply Lemma~\ref{lem:cover} to the $\ell$ roots $\sigma_i$ and
the three fixed roots $\tau_j$. The normalized characteristic
of the lift of $u$ is $T(r,u)+O(1)$. Dividing by $T(r,u)$
and letting first $r\to\infty$ and then $\epsilon\to0$, we obtain
\begin{equation}\label{eq:ram}
 \sum_{i=1}^{\ell}(1-1/d_i)
 \le\sum_{j=1}^3 1/n_j-1.
\end{equation}

Here $1<\sum_j 1/n_j\le3/2$. If some $n_j>2$, the right
side of \eqref{eq:ram} is less than $1/2$. Hence each
$\nu_i/m$ is an integer. But their sum is $2\sum_j1/n_j$,
strictly between two and three. If $n_1=n_2=n_3=2$, at most
one $\nu_i/m$ can fail to be an integer. Their sum is three,
so all are integers.

In the latter case all zero and pole orders of the quotient
in \eqref{eq:normal} are divisible by $m$. Divide the exponents
of the monic irreducible factors by $m$. This gives
$\widehat P(z,u)/\widehat Q(z,u)=bF(u)^m$ with $F\in S(f)(u)$ and
$b\in S(u)$, $b\not\equiv0$. The meromorphic function $S_u/F(u)$
has $m$th power $b$, so it is small. This contradicts
\eqref{eq:notin}.

Thus equality holds in \eqref{eq:budget}. If $t=2$, then $s=0$.
If $t=1$, then $s=2$ and $n_1=n_2=2$. If $t=0$, we have either
four fixed roots with all $n_j=2$ or three with $\sum_j1/n_j=1$.
In the latter case take $n_1\le n_2\le n_3$. Then $n_1\le3$.
If $n_1=2$, we have $(n_2-2)(n_3-2)=4$. Thus the triples are
\[
 (3,3,3),\qquad (2,4,4),\qquad (2,3,6).
\]

Let $k$ be the least common multiple of the $n_j$. Take $k=1$
if there is no fixed root. Put
\begin{equation}\label{eq:D}
 D(u)=M(u)^k\prod_{j=1}^s(u-\tau_j)^{k(1-1/n_j)},\qquad
 a=\frac{(u')^k}{D(u)}.
\end{equation}
By \eqref{eq:budget}, $\deg_u D=2k$. At each ordinary zero
of $M(u)$ the numerator of $a$ vanishes to order at least $k$.
At each ordinary $\tau_j$-point and each ordinary pole of $u$,
the numerator and denominator have equal orders. Hence $a$ has
no ordinary poles.

Write $N_0$ as in Section~\ref{sec:two}. Since $\widehat P$
and $\widehat Q$ have the same degree, \eqref{eq:normal} gives
\[
 N_0\left(r,\frac1{\widehat Q}\right)
 =N(r,(S_u)^m)+S(r,u)
 =(\deg_u\widehat Q)T(r,u)+S(r,u).
\]
By \eqref{eq:valiron} each factor of $\widehat Q$ contributes
at most its degree times $T(r,u)$, up to $S(r,u)$. Equality
must therefore hold for each factor. By \eqref{eq:D},
$N_0(r,1/D)=2kT(r,u)+S(r,u)$. Thus $m(r,1/D)=S(r,u)$
and \eqref{eq:ish} gives $m(r,a)=S(r,u)$.

Our choice of $L$ gives $D(0)\not\equiv0$. Hence $u^k/D(u)$
has the same ordinary poles as $1/D(u)$, with the same orders.
Its characteristic is $2kT(r,u)+S(r,u)$ by \eqref{eq:valiron},
so its other poles contribute only $S(r,u)$. Since
\[
 a=\left(\frac{u'}u\right)^k\frac{u^k}{D(u)}
\]
and $u'/u$ has only simple poles, $N(r,a)=S(r,u)$.
Thus $a\in S(u)$.

If $t=2$, then $k=1$ and \eqref{eq:D} gives $u'=aM(u)$,
contrary to \eqref{eq:notin}.

Suppose that $t=1$. Then $s=2$ and $n_1=n_2=2$. Denote
the moving root by $b$. By \eqref{eq:D},
\[
 (u')^2=F(z,u)=a(u-b)^2(u-\tau_1)(u-\tau_2),\qquad b'\ne0.
\]
Here $F_z$ and $F_u$ denote the partial derivatives of $F$
with respect to $z$ and $u$. Differentiation gives
\[
 \frac{u''}{u'}=\frac{F_z}{2F}+\frac{F_u}{2F}u'.
\]
Differentiate once more and use $(u')^2=F(z,u)$. Since
$F_z/F=a'/a-2b'/(u-b)$, we get
\[
 S_u=\frac{F_{zz}}{2F}-\frac{5F_z^2}{8F^2}
       +\frac{F_{uu}}2-\frac{3F_u^2}{8F}
       +\frac{2b'}{(u-b)^2}u'.
\]
The simple zero $\tau_1$ shows that $F(z,u)$ is not a square
in $S(f)(u)$. The conjugation $u'\mapsto-u'$ fixes
$(S_u)^m$. It therefore multiplies $S_u$ by an $m$th root of
unity. Applying it twice shows that this factor is $1$ or $-1$.
The coefficient of $u'$ is nonzero, so the factor cannot be $1$.
The sum of the first four terms has residue $-3F_u(z,\tau_1)/8$
at $u=\tau_1$. This residue is nonzero, so the factor cannot
be $-1$ either.

All the roots of $\widehat Q$ are therefore fixed. It follows
that $M=1$ and $D$ has constant coefficients. To compute $S_u$
from \eqref{eq:D}, put
\[
 A:=\frac{a'}{ka},\qquad B(u):=\frac{D_u}{kD},\qquad
 q:=A'-A^2/2,\qquad h(u):=B_u+B^2/2.
\]
Since $u''/u'=A+B(u)u'$, direct differentiation gives
\begin{equation}\label{eq:sk}
 S_u=q+h(u)(u')^2 .
\end{equation}
At $\tau_j$ the residue of $B$ is $1-1/n_j$. Hence the
coefficient of $(u-\tau_j)^{-2}$ in $h(u)$ is
$-(1-n_j^{-2})/2\ne0$. In the four-root case $k=2$ and
$S_u=q+ah(u)D(u)\in S(f)(u)$, a contradiction.

Let $b=k/\gcd(k,2)$. For the triples $(3,3,3)$, $(2,4,4)$
and $(2,3,6)$ the pairs $(k,b)$ are $(3,3)$, $(4,2)$ and
$(6,3)$, respectively.
By \eqref{eq:D} and \eqref{eq:sk},
\[
 (S_u-q)^b=h(u)^b(aD(u))^{2b/k}\in S(f)(u).
\]
By \eqref{eq:notin} and \eqref{eq:normal}, $S_u$ has a conjugate
$v\ne S_u$ over $S(f)(u)$. Since $(S_u)^m$ and $(S_u-q)^b$
belong to this field, we have
\[
 v=\xi S_u,\qquad v-q=\zeta(S_u-q),\qquad
 \xi^m=\zeta^b=1.
\]
Thus $(\xi-\zeta)S_u=(1-\zeta)q$. As $q\in S(u)$,
\eqref{eq:notin} gives $\xi=\zeta$. Since $\xi\ne1$ and $b$
is prime, we have $q=0$ and $b\mid m$.

If $A\ne0$, then $A'=A^2/2$ yields $A=-2/(z-z_*)$.
This would give a pole of order $2k$ in $a$ at $z_*$.
But $a=(u')^k/D(u)$ has pole order at most $k$ at every
finite point. At a zero of $u-\tau_j$ of order $e$ we have
$\ord a=k(e/n_j-1)$. At a pole of $u$ of order $e$ we have
$\ord a=k(e-1)$. No other point gives a pole.
Consequently $a$ is a nonzero constant.

It remains to identify the three equations in \textup{(ii)}.
Since $q=0$, we obtain from \eqref{eq:D} and \eqref{eq:sk}
\[
 (S_u)^b=a^{2b/k}
 \frac{\bigl(h(u)\prod_{j=1}^3(u-\tau_j)^2\bigr)^b}
      {\prod_{j=1}^3(u-\tau_j)^{2b/n_j}}.
\]
All coefficients are constant. Raise both sides to the power
$m/b$ and compare with \eqref{eq:normal}. By Lemma~\ref{lem:field}
the two rational functions of $u$ coincide. Since $L$ has
constant coefficients and $Q$ is monic, \eqref{eq:main} is autonomous.

Send the ordered poles to
$(0,1,-1)$ for $k=3,4$ and to $(4,-3,0)$ for $k=6$ by a
constant M\"obius transformation. The denominators in $(u')^k$
and $D(u)$ cancel since $\deg_u D=2k$. Thus \eqref{eq:D}
retains its form with a new nonzero constant $a$. We still
write $u$ for the transformed function.

Substitute $B(u)=\sum_{j=1}^3(1-1/n_j)/(u-\tau_j)$ in
$h(u)=B_u+B^2/2$. For $k=3,4,6$, respectively, we obtain
the following three polynomials for $h(u)\prod_{j=1}^3(u-\tau_j)^2$.
\[
 -\frac43\left(u^2+\frac13\right),\qquad
 -\frac32\left(u^2+\frac14\right),\qquad
 -14(u^2+5).
\]
The corresponding pole orders $2b/n_j$ are $(2,2,2)$,
$(2,1,1)$ and $(3,2,1)$. Absorbing the constant factors into
$c$, we obtain \eqref{eq:cubic-schwarzian},
\eqref{eq:quartic-schwarzian} and \eqref{eq:sextic-schwarzian},
respectively. Each quadratic has two distinct zeros, neither
of which is a pole. In any coordinate the poles and their
orders determine these zeros, since they determine $B$ and
hence $h$.

This exhausts the possibilities in \eqref{eq:budget}. In each
of \eqref{eq:cubic-schwarzian}--\eqref{eq:sextic-schwarzian}
the right-hand side has a pole of order not divisible by $b$.
If \textup{(i)} also held, the same rational function would
equal $R(z,L^{-1}(u))^b$ by Lemma~\ref{lem:field}, which is
impossible. The two alternatives are therefore disjoint.
\end{proof}

\subsection*{AI Declaration}
We developed the proofs using ideas from
\cite{Ishizaki1991,Ishizaki1997,Liu2025,FirstPower} for the
classification and \cite{Laine1993,ZhangLiaoWuZhao2024} for
the Laurent series. In our derivations, GPT-6.1 sol helped
only with computing the Laurent expansions.

We also used it to transcribe uploaded images of our handwritten
manuscript, assemble this preliminary draft, polish the English
and check for errors. It made provisional changes to some symbols
and their definitions to avoid conflicts in notation. We take
full responsibility for the manuscript.

\begingroup\raggedright

\endgroup
\end{document}